\documentclass[12pt,a4paper,english]{smfart}
\usepackage[english]{babel}
\usepackage{ragged2e}
\usepackage{smfthm, mathabx}
\usepackage{stmaryrd}
\usepackage{amssymb}
\usepackage{amsmath}
\usepackage{amsthm}
\usepackage{amsfonts}
\usepackage{graphicx}
\usepackage{enumerate}
\usepackage{comment}

\usepackage{tikz-cd}
\usepackage{tikz}
\usetikzlibrary{arrows.meta, decorations.markings}

\definecolor{edgeone}{HTML}{0072B2}
\definecolor{edgetwo}{HTML}{D55E00}
\definecolor{edgethree}{HTML}{009E73}
\definecolor{edgefour}{HTML}{8E44AD}
\definecolor{edgefive}{HTML}{A87900}

\usetikzlibrary{intersections}

\usepackage{appendix}

\usepackage{euscript,mathrsfs}
\usepackage{longtable}
\usepackage{dsfont}

\usepackage[OT2,T1]{fontenc}

\usepackage[all,cmtip, dvips]{xy}

\usepackage{calrsfs}

\makeatletter
\def\thm@space@setup{%
  \thm@preskip=\parskip \thm@postskip=0pt
}
\makeatother

\xyoption{all}

\usepackage{float}

\usepackage{fullpage}

\usepackage{color}
\usepackage{xcolor}

\newtheorem{Theorem}{Theorem}
\newtheorem{prp}{Proposition}
\newtheorem{Exa}{Example}

\newtheorem{coco}{Corollary}

\author[Simone Blumer]{Simone Blumer}
\address{Dipartimento di Matematica e Applicazioni, Università di Milano-Bicocca, 20125 Milano, Italy}
 \email{simone.blumer@unimib.it}

 \author[Vladimir Gorchakov]{Vladimir Gorchakov}
\address{Department of Mathematics, Western University, London, Ontario, Canada N6A5B7}
 \email{vgorchak@uwo.ca}

\author[Oussama Hamza]{Oussama Hamza}
\address{Institute for Advanced Studies in Mathematics, Harbin Institute of Technology, Harbin, China 150001}
\email{ohamza3@uwo.ca}

\title{Right angled Groups, Cohomology, and absolute Galois Groups}

\thanks{}

\newcommand{\F}{\mathbb{F}}
\newcommand{\Z}{\mathbb{Z}}
\newcommand{\NN}{\mathbb{N}}

\newcommand{\bz}{\mathbf{z}}
\newcommand{\bzeta}{{\boldsymbol{\zeta}}}

\DeclareMathOperator{\gr}{gr}
\DeclareMathOperator{\Gr}{Gr}

\DeclareMathOperator{\grad}{Grad}

\newcommand{\bX}{{\mathbf{X}}}
\newcommand{\bE}{{\mathbf{E}}}
\newcommand{\bD}{{\mathbf{D}}}

\newcommand{\bDelta}{{\boldsymbol{\Delta}}}

\renewcommand{\O}{{\mathcal O}}

\newcommand{\PP}{{\mathcal P}}

\newcommand{\E}{{\mathcal E}}
\newcommand{\Ll}{{\mathcal L}}

\newcommand{\A}{{\mathcal A}}
\renewcommand{\AA}{{\mathbb A}}

\renewcommand{\i}{{\mathbf i}}

\renewcommand{\L}{{\rm L}}

\newcommand{\set}[2]{\left\lbrace{#1}\,\middle\vert\,{#2}\right\rbrace}
\newcommand{\pres}[2]{\left\langle{#1}\,\middle\vert\,{#2}\right\rangle}
\newcommand{\gen}[1]{\left\langle{#1}\right\rangle}

\usepackage{fancyhdr}
\usepackage[colorlinks=true, citecolor=red, linkcolor=red, urlcolor=magenta]{hyperref}

\begin{document}

\begin{abstract}
We study cohomological and Galois theoretic properties of two classes of pro-$2$ groups: 
$\Delta$-right angled Artin Groups ($\Delta$-RAAGs) and pro-$2$ right angled Coxeter Groups (RACGs).

We establish the Koszul property of $\Delta$-RAAGs and explicitly compute their cohomology algebras. As a consequence, we deduce that $\Delta_0$-RAAGs satisfy the strong Massey vanishing property. We also characterize $\Delta_0$-RAAGs arising as maximal pro-$2$ Galois groups in characteristic different from $2$: their underlying graphs are precisely threshold graphs.

Using pro-$2$ RACGs, we exhibit infinitely many (nonabelian) pro-$2$ groups satisfying the Bloch-Kato, the Koszul, and the strong Massey vanishing properties without being realizable as such Galois groups. Finally, using a construction of Davis and Januszkiewicz, we show that every $\Delta_0$-RAAG embeds as an open subgroup of a pro-$2$ RACG.


     


 \end{abstract}




\maketitle

\subsection*{Context}
Detecting absolute Galois groups of fields among all profinite groups is a major problem in modern Galois theory. Several properties of absolute Galois groups have been studied, to address this problem, such as the Koszul~\cite{ MPPT, MPQT2, MPQT1, posit2}, the Milnor-Bloch-Kato~\cite{Milnor, voe}, the Elementary type~\cite{efrat2,minac1986galois, Minacspira}, 
and the Massey vanishing~\cite{hamza2025masseyproductsunipotentextensions, Harpaz, Mairestrong, Scavia, merkurjev2024degenerate, minavc2015kernel, minavc2016triple} properties. 


Most of these properties factor through maximal pro-$p$ quotients, for~$p$ a fixed prime number. 
A recent approach to studying maximal pro-$p$ quotients of absolute Galois groups is to classify them within a specific class of pro-$p$ groups. This approach was initiated by Snopce-Zalesskii~\cite{ilirPavel} with the class of pro-$p$ right angled Artin groups (RAAGs). This class also plays a fundamental role in geometric group theory and combinatorics (see~\cite{barth, charney}). Later, the first author, together with Quadrelli and Weigel, extended this approach to mixed graphs~\cite{sb_qw}. All maximal pro-$p$ quotients of absolute Galois groups among these classes satisfy the Koszul and the Massey vanishing properties. Some other groups in these classes satisfy these properties without being maximal pro-$p$ quotients of absolute Galois groups, e.g.\ \cite{sb_cq,cassquad,BKprop}.

The third author~\cite{Delta-RAAGs}, together with Maire, Min{\'a}{\v c} and Tân, focused on the case~$p=2$ and introduced the class of~$\Delta$-right angled Artin groups ($\Delta$-RAAGs). These groups are defined by the following data. Given an undirected graph~$\Gamma \coloneq (\bX, \bE)$, the (pro-$2$)-right angled Artin Group~$G_\Gamma$ is defined by the (pro-$2$)-presentation:
$$G_\Gamma \coloneq \pres{ \tau_x:\, x\in \bX}{ \tau_u\tau_v=\tau_u\tau_v:\, \{u,v\}\in \bE}_{\text{pro-}2}.$$
Let $\Delta\coloneq \gen{\tau_{0}}$ be the finite group of order $2$. We say that a vector~$\bz\in G_{\Gamma}^{\bX}$ is admissible if the following map is well-defined:
$$\delta_{\bz}\colon \Delta \to {\rm Aut}(G_\Gamma); \quad \delta_{\bz}(\tau_0)\colon \tau_x\mapsto (\tau_x^{-1})^{z_x}\coloneq z_x^{-1}\tau_x^{-1} z_x.$$
The~$\Delta$-RAAG, with underlying graph~$\Gamma$ and admissible vector~$\bz\in G_\Gamma^\bX$ is defined as the split extension
$$G_{\Gamma,\bz}\coloneq G_\Gamma\rtimes_{\delta_{\bz}(\tau_0)}\Delta.$$
By \cite[Theorem~A]{Delta-RAAGs}, the class of $\Delta$-RAAGs contains the class~$\PP$ of maximal pro-$2$ quotients of absolute Galois groups of formally real Pythagorean fields of finite type. Furthermore, it was shown in~\cite{Delta-RAAGs} (see also Lemma~\ref{unique graph}), that every group in~$\PP$ is defined by a unique graph. We denote this class of graphs by~$\Gr(\PP)$.

Note that~$\bz_0\coloneq (1,\dots, 1)\in G_{\Gamma}^\bX$ is always admissible, and we say that a group $G$ is a $\Delta_0$-RAAG if it is isomorphic with $G_{\Gamma,\bz_0}$ for some graph $\Gamma$. 
The class of~$\Delta_0$-RAAGs, is the easiest possible subclass of~$\Delta$-RAAGs. This paper mainly focuses on this subclass. 

\subsection*{Main results}
We state the results obtained in this paper.

\subsection*{The Koszul property on~$\Delta$-RAAGs}

Our first result describes the cohomology algebra of~$\Delta$-RAAGs in terms of generators and relations (see Theorem~\ref{coho of Delta-RAAGs2} and~Definition~\ref{twisted graph algebra} for the precise statement). This can be made explicit by means of the theory of quadratic restricted Lie algebras~\cite[Proposition~$1$]{Hamza25} and~\cite{sb_kosz,sb_traags}. As a consequence, we can compute several invariants associated to~$\Delta$-RAAGs. Given a graph~$\Gamma$, we also denote by~$\Gamma(t)\coloneq \sum_{n\in \NN} c_n(\Gamma) t^n$ the clique polynomial of $\Gamma$, where~$c_n(\Gamma)$ is the number of~$n$-cliques, i.e.\ complete subgraphs of~$\Gamma$ with~$n$ vertices.

\begin{Theorem}[See Theorem~\ref{coho of Delta-RAAGs2} and Corollary~\ref{gochaDelta}]\label{theo2}
    Let~$G=G_{\Gamma,\bz}$ be a~$\Delta$-RAAG, with defining graph~$\Gamma$. Then~$G$ has the Koszul property. Furthermore, we have an explicit presentation of~$H^\bullet(G)$ in terms of generators and relations (Theorem~\ref{coho of Delta-RAAGs2}), and:
    $$gocha(G,t)=\frac{1+t}{\Gamma(-t)}, \quad \text{and} \quad H^\bullet(G,t)=\frac{\Gamma(t)}{1-t}.$$

    Finally, a minimal presentation of~$G_{\Gamma,\bz}$ is given by:
    \[ \pres{\tau_0,\tau_x:\, x\in \bX}{\tau_0^2=[\tau_v,\tau_w]=\tau_u^{\tau_0}\tau_u^{z_u}=1:\, u\in \bX,\, \{v,w\}\in \bE}_{\text{pro-}2}.\]
\end{Theorem}

The rest of the paper focuses on~$\Delta_0$-RAAGs. For instance, we show in Theorem~\ref{iso free} that any~$\Delta$-RAAG on an edgeless graph is a~$\Delta_0$-RAAG. This subclass also allows one to produce several pro-$2$ groups that are not maximal pro-$2$ quotients of absolute Galois groups but still satisfy the (strong) Massey vanishing property. We refer to Definition~\ref{defi strong} for the definition of the strong Massey vanishing property.

\begin{coco}[See Theorems \ref{coho of Delta-RAAGs2} and \ref{strong Massey}]
    Assume that~$G_{\Gamma,\bz_0}$ is a~$\Delta_0$-RAAG. Then the cohomology algebra~$H^\bullet(G_{\Gamma, \bz_0})$ is commutative and presented by
    \begin{enumerate}
        \item generators~$\chi_{0}$, and~$\chi_x$ for~$x\in \bX$,
        \item relations\begin{itemize}
            \item[$\bullet$]~$\chi_u \cup \chi_v=0$ for~$\{u,v\}\notin \bE$, $u\neq v$,
            \item[$\bullet$]~$\chi_0\cup \chi_x=\chi_x^2$ for~$x$ in~$\bX$. 
        \end{itemize}
    \end{enumerate}

    Consequently, if~$G$ is a~$\Delta_0$-RAAG, then it satisfies the strong Massey vanishing property.
\end{coco}

\subsection*{Threshold graphs and absolute Galois groups}
Our second result characterizes all groups in~$\PP$ which are~$\Delta_0$-RAAGs. We call this class~$\PP_0$, and we study the associated class of graphs~$\Gr(\PP_0)$.

We say that a graph $\Gamma$ is a threshold graph if it does not contain any induced subgraph isomorphic to either the square graph $C_4$, the line $P_4$ on $4$ vertices, or~$2K_2$, two (disjoint) copies of an edge. Using a characterization of finite threshold graphs via elementary constructions~\cite[Theorem~$1.2.4$]{threshold}, we deduce the following. 
\begin{Theorem}[See Theorem \ref{pyth delta_0}]
    The $\Delta_0$-RAAG on a finite graph $\Gamma$ belongs to $\mathcal P$ if and only if $\Gamma$ is a threshold graph. Concretely, the class~$\Gr(\PP_0)$ is the class of threshold graphs.
\end{Theorem}

The subsection~\ref{bin rep} also gives a binary representation of threshold graphs, which allows one to easily compute their clique polynomials.

\subsection*{Galois theoretic properties and pro-$2$ RACGs}
Let us recall that a pro-$p$ group~$G$ is Bloch-Kato if the algebra~$H^\bullet(C)$ is quadratic for any closed subgroup~$C$ of~$G$. By the celebrated proof of the Bloch-Kato conjecture by Rost and Voevodsky~\cite{voe,BKprop}, if~$G$ is a maximal pro-$p$ quotient of an absolute Galois group, then it is Bloch-Kato. We refer to~\cite{BKprop, quadrelli2014cohomology} for further details on the Bloch-Kato property. This paper provides several examples of nonabelian pro-$2$ groups with the Bloch-Kato, the strong Massey vanishing and the Koszul properties, which are not maximal pro-$2$ quotients of absolute Galois groups. 


For this purpose, we study pro-$2$ right angled Coxeter groups (RACG). Recall that the pro-$2$ RACG, with underlying graph~$\Gamma\coloneq (\bX, \bE)$, denoted by~$\Gamma\bDelta$, is the quotient of the pro-$2$ RAAG, defined by the graph $\Gamma$,
by the closed normal subgroup generated by the squares $\tau_x^2$, $x\in \bX$, of the canonical generators.
Similarly to RAAGs, the RACGs also play a fundamental role in geometric group theory and combinatorics. But contrary to pro-$p$ RAAGs, pro-$2$ RACGs rarely occur as absolute Galois groups. 

\begin{Theorem}[See Proposition~\ref{cohomology Coxeter} and Theorem~\ref{Delta-RAAGs which are RACGs} and Corollary~\ref{Droms and not Galois}]\label{Theo Cox}
Let~$\Gamma$ be a finite simple graph.
\begin{enumerate}
    \item[(i)] The group~$\Gamma \bDelta$ has the Koszul and the strong Massey vanishing properties.

    \item[(ii)] Assume that~$\Gamma$ is a Droms graph, i.e., it contains neither~$C_4$ nor~$P_4$ as induced subgraphs. Then~$\Gamma\bDelta$ is Bloch-Kato.
\end{enumerate}

In addition, the following assertions are equivalent:
\begin{enumerate}

    \item[(a)] The graph~$\Gamma$ is edgeless.
    
    \item[(b)] The group~$\Gamma \bDelta$ is a maximal pro-$2$ quotient of an absolute Galois group.

    \item[(c)] The group~$\Gamma\bDelta$ is isomorphic to a~$\Delta$-RAAG.
\end{enumerate}
    
\end{Theorem}

In contrast to the case of pro-$p$ RAAGs studied by Snopce and Zalesskii~\cite[Theorem~$1.2$]{ilirPavel}, the Bloch-Kato property of pro-$2$ RACGs is not equivalent to their realizability as maximal pro-$2$ quotients of absolute Galois groups.

\begin{Exa}
    For any~$d\geq 1$, the groups~$\Delta^d \times (\Delta \amalg \Delta)$ have the Koszul, the strong Massey vanishing and the Bloch-Kato properties but they are not maximal pro-$2$ quotients of absolute Galois groups.
\end{Exa}

\subsection*{$\Delta_0$-RAAGs and pro-$2$ RACG}
Our last result shows that~$\Delta_0$-RAAGs embed into pro-$2$ RACG. 
For any graph~$\Gamma\coloneq (\bX, \bE)$ on $d_\Gamma\coloneq |\bX|$ vertices, Davis and Januszkiewicz~\cite{DAVIS2000229} showed that the abstract RAAG~$G_\Gamma$ is a finite-index subgroup of an abstract RACG on some graph~$\Gamma''$ with $2d_\Gamma$ vertices. The graph~$\Gamma''\coloneq (\bX'', \bE'')$ can be constructed as follows:
\begin{enumerate}
    \item[(i)] the set of vertices is given by~$\bX''\coloneq \bX\amalg \bX'$ with a bijection~$\iota\colon \bX\simeq \bX'$,

    \item[(ii)] the set of edges is given by~$\bE''\coloneq \bE\cup \{ \{u',v\}, \{u',v'\}\}$ for pairwise distinct~$u',v'\in \bX'$ and~$\iota(v)\neq u'$. 
\end{enumerate}


Following the strategy of Davis and Januszkiewicz~\cite{DAVIS2000229}, we infer the following result:

\begin{Theorem}[See Theorem~\ref{iso Coxeter}]\label{theo1}
    Let~$G$ be a~$\Delta_0$-RAAG, with nonempty underlying graph~$\Gamma$. Then~$G$ is an open subgroup of~${\Gamma''}\bDelta$, the pro-$2$ RACG with underlying graph~$\Gamma''$,  of finite-index~$2^{d_\Gamma-1}$.
\end{Theorem}

As an easy consequence, we infer Corollary~\ref{virt BK}:
    The groups~$C_4\bDelta$ and~$P_4\bDelta$ are virtually Bloch-Kato. They both have an open subgroup which is Bloch-Kato.

 Finally, the techniques developed in the proof of Theorem~\ref{theo1}, combined with the work of the third author~\cite{hamza2026filtrations}, provide us with several new results on the graph~$\Gamma''$. Notice that our arguments are purely group theoretic and not combinatorial.

\begin{prp}[See Theorem~\ref{clique pol} and Lemma~\ref{iso sec}]\label{prop1}
    If~$\Gamma$ is a nonempty graph, then we have the equality:
    $$\Gamma''(u)=(1+u)^{d_\Gamma}\times\Gamma \left(\frac{u}{1+u}\right).$$
    Furthermore~$\Gamma_1''\simeq \Gamma_2''$ if and only if~$\Gamma_1\simeq \Gamma_2$.
\end{prp}




\subsection*{Acknowledgments}
The first and third authors are grateful to their common brother Julian Feuerpfeil for his interest in this work, discussions on the Koszul property for~$\Delta$-RAAGs, and several helpful comments to improve the exposition. They are also grateful to Thomas Weigel and Claudio Quadrelli for organizing several visits and meetings between the first and the third authors to the University of Milano-Bicocca and their strong interests in this work.
The second and the third author are thankful to Keping Huang for supporting a visit of the second author to HIT. A part of this paper was written during visits of the third author to SNU and KNUE. The third author is grateful to his hosts Joachim Koenig, Donghyeok Lim and Dohyeong Kim. Above all, he is especially grateful to Heon Lee and Yeeun Park for organizing these visits.
He also wishes to thank Zhizheng Yu, Yuanyuan Jing, Xiaoqi Lu, Christian Maire, Ting Lu, Elyes Boughattas, Olivier Wittenberg, Iq Souza, Luis Paris, Baptiste Cerclé, Mathieu Florence, J{\'a}n Min{\'a}{\v c} and Jun Wang for several discussions and their interest in this work.
Finally, the first author is grateful to Daniele Santospirito for his valuable suggestions and keen interest in the project.

\subsection*{Notations}
We essentially follow the notations from~\cite{hamza2026filtrations,Delta-RAAGs}. Let~$G$ be a finitely presented pro-$2$ group. If~$x,y$ are elements of~$G$, we denote the commutator by~$\lbrack x,y\rbrack\coloneq x^{-1}y^{-1}xy$ and the conjugation by~$x^y\coloneq y^{-1}xy$.

$\bullet$ We denote by~$\{G_n\}_{n\in \NN}$ the Zassenhaus filtration of~$G$; ~$\Ll(G)\coloneq \bigoplus_{n\in \NN} \Ll_n(G)$ is the graded $2$-restricted Lie algebra, with~$\Ll_n(G)\coloneq G_n/G_{n+1}$, and $\E(G)\coloneq \bigoplus_n \E_n(G)$ is the~$2$-restricted envelope of~$\Ll(G)$. We define~$H^\bullet(G)\coloneq \bigoplus_{n\in \NN}H^n(G)$ the (continuous) cohomology algebra of~$G$ over~$\F_2$.

$\bullet$ When they are well defined, we introduce:
$$gocha(G,t)\coloneq \sum_{n\in \NN} c_n(G)t^n, \quad \text{and}\quad H^\bullet(G,t)\coloneq \sum_{n\in \NN} h^n(G)t^n,$$
where~$c_n(G)\coloneq \dim_{\F_2}\E_n(G)$ and~$h^n(G)\coloneq \dim_{\F_2} H^n(G)$.
These are called the gocha series and the Poincaré series of~$G$, respectively.

$\bullet$ We say that~$G$ (or a graded restricted Lie algebra~$\Ll$) has the Koszul property, if the algebra~$\E(G)$ (resp. the universal envelope~$\E$ of~$\Ll$) is a Koszul associative algebra. In that case, by~\cite[Proposition~$1$]{Hamza25}, the algebras~$\E(G)$ and~$H^\bullet(G)$ are quadratic duals and we have from~\cite[Chapter~$2$, Corollary~$2.2$]{pp}:
$$gocha(G,t)\cdot H^\bullet(G,-t)=1.$$

$\bullet$ Let~$\Gamma \coloneq (\bX, \bE)$ be an undirected graph and~$\Delta\coloneq \Z/2\Z$. We define~$\Gamma(t)\coloneq \sum_{n\in \NN} c_n(\Gamma) t^n$, where~$c_n(\Gamma)$ is the number of~$n$-cliques of~$\Gamma$, i.e.\ complete subgraphs with~$n$ vertices of~$\Gamma$. We use the notations ~$\Gamma_1\amalg\Gamma_2$ and~$\Gamma_1\nabla\Gamma_2$ to denote the disjoint union and the join of the graphs $\Gamma_1$ and~$\Gamma_2$, respectively.
Throughout, graphs are finite, simple and undirected. An
edgeless graph has no edges. The empty graph has no vertices. A nonempty graph has
at least one vertex.

$\bullet$ We denote by~$G_\Gamma$ and $\Ll_\Gamma\coloneq \bigoplus_{n\in \NN}\Ll_{\Gamma,n}$ the pro-$2$ right angled Artin group and the right angled Artin $2$-restricted graded Lie algebra presented, respectively, by:
\begin{equation*}
    \begin{aligned}
       G_\Gamma\coloneq &\pres{ \tau_x:\, x\in \bX}{\lbrack \tau_{u}, \tau_{v}\rbrack=1: \{u,v\}\in \bE}_{\text{pro-}2},\quad \text{and}
        \\
        \Ll_\Gamma \coloneq &\pres{X_u:\, u\in \bX}{\lbrack X_u,X_v\rbrack =0:\, \{u,v\}\in \bE}_{\text{$2$-restr}}.
    \end{aligned}
\end{equation*}

$\bullet$ Similarly, we write~$\Gamma \boldsymbol{\Delta}$ for the pro-$2$ RACG associated with~$\Gamma$. This is the graph product of the family of~$2$-groups~$\bDelta\coloneq \{\Delta(x)\coloneq \Delta\}_{x\in \bX}$ by~$\Gamma$. Alternatively, we note that~$\Gamma \bDelta$ is the quotient of~$G_\Gamma$ by the closed normal subgroup generated by~$\{\tau_x^2: x\in \bX\}$.

\section{Admissible vectors and prerequisites on~\texorpdfstring{$\Delta_0$}{Delta0}-RAAGs}
We start this section with some prerequisites on~$\Delta$-RAAGs.

\subsection{Prerequisites on~$\Delta$-RAAGs}
Let~$\bz\coloneq (z_x)_{x\in \bX}$ be a vector in $(G_\Gamma)^{\bX}$ and $\bzeta\coloneq (\zeta_x)_{x\in \bX}$ be a vector in~$(\Ll_{\Gamma,1})^\bX$. 

\begin{defi}[Admissible vectors]
We say that~$\bz$ (resp.\ $\bzeta$) is an \textbf{admissible vector} on~$\Gamma$, if the map 
$$\delta_{\bz}\colon G_\Gamma \to G_{\Gamma}, \tau_x\mapsto (\tau_x^{-1})^{z_x}\coloneq z_x^{-1}\tau_x^{-1} z_x\quad (\text{resp. } \delta_{\bzeta}\colon \Ll_\Gamma \to \Ll_\Gamma, X_x\mapsto X_x^2+\lbrack X_x, \zeta_{x}\rbrack)$$
extends to a well-defined automorphism of order~$2$ (resp.\ to a nilpotent derivation of index~$2$ and degree one). 
\end{defi}

\begin{exem}
    For instance, the vectors~$\bz_0=(1,\dots ,1)\in G_\Gamma^\bX$ and~$\bzeta_0\coloneq (0,0,\dots, 0)\in \Ll_\Gamma^\bX$ are admissible on any~$\Gamma$ with set of vertices~$\bX$.
\end{exem}

Given admissible vectors~$\bz$ and~$\bzeta$ on~$\Gamma$, we define the~$\Delta$-RAAG $G_{\Gamma, \bz}$ and the~$\Delta$-graph Lie algebra (or~$\Delta$-right angled Lie Algebra) $\Ll_{\Gamma,\bzeta}$ as the pro-$2$ group and the~$2$-restricted graded Lie algebra: 
$$G_{\Gamma, \bz}\coloneq G_\Gamma \rtimes_{\delta_{\bz}} \Delta, \quad \text{and} \quad \Ll_{\Gamma, \bzeta}\coloneq \Ll_\Gamma \rtimes_{\delta_{\bzeta}}\Delta.$$
The group~$G_{\Gamma, \bz}$ and the~$2$-restricted Lie algebra~$\Ll_{\Gamma,\bzeta}$ are thus presented, respectively, by:
\begin{equation*}\label{eq:Delta-RAAGs}
    \begin{aligned}
        G_{\Gamma,\bz}\coloneq& \pres{ \tau_0, \tau_x:\, x\in \bX}{ \tau_0^2=\lbrack \tau_{u}, \tau_{v}\rbrack= \tau_0\tau_x\tau_0z_x^{-1}\tau_{x}z_x=1:\,\{u,v\}\in \bE,\,x\in \bX}_{\text{pro-}2}
        \\ \Ll_{\Gamma,\bzeta}\coloneq &\pres{ X_0, X_x:\, x\in \bX}{ X_0^2=\lbrack X_u, X_v\rbrack= [X_0+\zeta_x, X_x]+X_x^2=0:\, \{u,v\}\in \bE}_{\text{$2$-restr}}.
    \end{aligned}
\end{equation*}
When the defining graph is well understood, we denote these objects by $G_\bz$ and $\Ll_\bzeta$, respectively.
The grading~$\{\Ll_{\Gamma,\bzeta,n}\}_{n\in \NN}$ of $\Ll_{\Gamma,\bzeta}$ is obtained by setting the degree of the canonical generators $X_0,X_w, w\in \bX$ to one.

We denote by~$\PP$ the class of maximal pro-$2$ quotients of absolute Galois of formally real Pythagorean fields (RPF). For the convenience of the reader, we recall from~\cite{Delta-RAAGs} the following result:

\begin{lemm}\label{unique graph}
    Assume that~$G$ is in~$\PP$. Then~$G$ is a $\Delta$-RAAG defined by a unique graph, up to isomorphism.
\end{lemm}

\begin{proof}
 From~\cite[Theorem~A]{Delta-RAAGs}, all groups in~$\PP$ are~$\Delta$-RAAGs.  
 Since~$G$ is in~$\PP$, from~\cite[Theorem~$2.6$]{Delta-RAAGs}, there exists a unique map~$\phi\colon G \to \Delta$ which maps every involution to the nontrivial element of~$\Delta$, its kernel is~$G_\Gamma$ for some graph~$\Gamma$, and~$G$ is a~$\Delta$-RAAG with underlying graph~$\Gamma$. Let us show the unicity of the graph.

    Assume that~$G$ is also a~$\Delta$-RAAG with underlying graph~$\Gamma'$. Since~$G_{\Gamma'}$ is torsion-free, then the natural surjection~$\phi'\colon G \to \Delta$ maps every involution to the nontrivial element of~$\Delta$. Therefore, since~$G$ is in~$\PP$ and the uniqueness of $\phi$, we have~$\phi=\phi'$. Thus, we have the following commutative diagram:

    \centering{
\begin{tikzcd}
1 \arrow[rr] &  & G_{\Gamma} \arrow[rr] &  & G \arrow[rr, "\phi"] \arrow[dd, two heads, hook] &  & \Delta \arrow[dd, two heads, hook] \arrow[rr] &  & 1 \\
             &  &                           &  &                                                                 &  &                                               &  &   \\
1 \arrow[rr] &  & G_{\Gamma'} \arrow[rr] &  & G \arrow[rr, "\phi'"]                             &  & \Delta \arrow[rr]                             &  & 1
\end{tikzcd}
    }

    \justifying
 This diagram gives an isomorphism~$G_{\Gamma}\simeq G_{\Gamma'}$. Thus, from~\cite[Lemma~$1.4$]{Delta-RAAGs}, we have~$\Gamma\simeq \Gamma'$.
\end{proof}

Lemma~\ref{unique graph} allows us to introduce~$\Gr(\PP)$, the class of underlying graphs of~$\PP$. This class is very delicate to study. This paper proposes to study the subclasses~$\PP_0$ and~$\Gr(\PP_0)$ defined below.


\begin{defi}[$\Delta_0$-structures]
    We say that a~$\Delta$-RAAG~$G_{\Gamma,\bz}$ and a~$\Delta$-graph Lie algebra~$\Ll_{\Gamma,\bzeta}$ are~$\Delta_0$-RAAG and~$\Delta_0$-graph Lie algebra if there exist isomorphisms:
    $$G_{\Gamma,\bz}\simeq G_{\Gamma,\bz_0}, \quad \text{and} \quad \Ll_{\Gamma,\bzeta}\simeq \Ll_{\Gamma,\bzeta_0}.$$

    We define by~$\PP_0$ the groups in~$\PP$ which are~$\Delta_0$-RAAGs. From Lemma~\ref{unique graph}, we introduce~$\Gr(\PP_0)$ the class of underlying graphs of~$\PP_0$.
\end{defi}

We recall (see for instance~\cite[Lemma~$1.6$]{Hamza25}) that we have an isomorphism\[\varPsi_\Gamma \colon \Ll(G_\Gamma)\xrightarrow{\sim} \Ll_\Gamma.\] In particular, for any~$z\in G_{\Gamma}$ we define~$\varepsilon(z)$ by:
\[\varepsilon(z)\coloneq \varPsi_\Gamma(Z)\in \Ll_{\Gamma,1}, \text{ where $Z\coloneq z\cdot(G_\Gamma)_2$ is the image of $z$ modulo } (G_{\Gamma})_2.\]
If~$\bz$ is an admissible vector on~$\Gamma$, we put~$\varepsilon(\bz)\coloneq (\varepsilon(z_x))_{x\in \bX}\in \Ll_{\Gamma,1}^\bX$. The following fundamental result from~\cite{Delta-RAAGs} links~$\Delta$-RAAGs and~$\Delta$-graph Lie algebras.

\begin{theo}\label{filt delta}
    If~$\bz$ is admissible on~$\Gamma$, then~$\varepsilon(\bz)$ is also admissible on~$\Gamma$. Furthermore, we have an isomorphism of graded Lie algebras~$\Ll(G_{\Gamma,\bz})\simeq \Ll_{\Gamma,\varepsilon(\bz)}$. Moreover, for every~$n\geq 2$, we have~$G_{\Gamma, \bz, n}\simeq G_{\Gamma, n}$.
        Consequently:
    $$gocha(G_{\Gamma, \bz},t)=\frac{1+t}{\Gamma(-t)}.$$
\end{theo}

\begin{proof}
    See~\cite[Theorem~$1.10$ and Corollary~$1.12$]{Delta-RAAGs}.
\end{proof}

Theorem~\ref{coho of Delta-RAAGs2} will show that the algebra~$H^\bullet(G_{\Gamma,\bz})$ only depends on~$\Gamma$ and~$\varepsilon(\bz)$.
\subsection{Necessary conditions on admissible vectors}
Let~$\bzeta$ in~$\Ll_\Gamma^{\bX}$ be an admissible vector on~$\Gamma$. For every~$x,y \in \bX$, we define coefficients~$\alpha_{\bzeta}(x,y)\in \F_2$ by: $\zeta_x\coloneq \sum_{y\in \bX}\alpha_{\bzeta}(x,y)X_y$. Clearly, we can assume that~$\alpha_{\bzeta}(x,y)=0$ if either $x=y$, or $x$ and $y$ are adjacent in $\Gamma$. Thus, the vector~$\bzeta$ gives a matrix~$\boldsymbol{\alpha}_{\bzeta}$ in~$M_{\bX\times \bX}(\F_2)$ with zero diagonal. We say that a matrix~$\boldsymbol{\alpha}$ is admissible over~$\Gamma$, if~$\boldsymbol{\alpha}=\boldsymbol{\alpha}_{\bzeta}$ for some admissible vector~$\bzeta$ on~$\Gamma$. We define by~${\rm Adm}(\Gamma)$ the set of admissible matrices. In this subsection, we investigate some necessary conditions on the set~${\rm Adm}(\Gamma)$.

\begin{exem}
    If~$\Gamma$ is a complete graph, then~${\rm Adm}(\Gamma)$ only contains the zero matrix.

\end{exem}


\begin{theo}\label{admissible conditions}
    If~$\bzeta$ is an admissible vector over~$\Gamma$, then for every~$x,y\in \bX$:
    

    $$\alpha_{\bzeta}(x,y)\alpha_{\bzeta}(y,x)=0.$$
\end{theo}

\begin{proof}

        Since~$\bzeta$ is admissible, we have, in~$\Ll_{{\Gamma, \bzeta,3}}\simeq \Ll_{\Gamma,3}$, the identity:
    $$\lbrack X_0,X_u\rbrack=X_u^2+\alpha_{\bzeta}(u,v)\lbrack X_u,X_v\rbrack +A_u,$$ where $A_u\coloneq \sum_{w\neq u,v}\alpha_{\bzeta}(u,w)\lbrack X_u,X_w\rbrack$. Similarly: 
    $$\lbrack X_0,X_v\rbrack =X_v^2+\alpha_{\bzeta}(v,u)\lbrack X_v,X_u\rbrack+A_v.$$ 
    Now, for simplicity and without loss of generality, suppose that $\alpha_{\bzeta}(u,v)=1$, and put~$\alpha\coloneq \alpha_{\bzeta}(v,u)$. To conclude, we need to show that~$\alpha=0$.
    
    We have, in~$\Ll_{\Gamma, \bzeta,3}\simeq \Ll_{\Gamma,3}$ the following equalities:
     \begin{align*}
        &0=\lbrack X_0^2,X_u\rbrack =\lbrack X_0,X_u^2+\lbrack X_u,X_v\rbrack +A_u\rbrack\\
        &=\lbrack \lbrack X_0,X_u\rbrack ,X_u\rbrack+\lbrack X_0,\lbrack X_u,X_v\rbrack \rbrack +\lbrack X_0,A_u\rbrack \\
        &=\lbrack X_u^2+\lbrack X_u,X_v\rbrack +A_u,X_u\rbrack +\lbrack X_u^2+\lbrack X_u,X_v\rbrack +A_u,X_v\rbrack +\\
        &\phantom{spacespacespace}+\lbrack X_u,X_v^2+\alpha \lbrack X_v,X_u\rbrack +A_v\rbrack +\lbrack X_0,A_u\rbrack \\
        &=\lbrack X_u^2,X_v\rbrack +\lbrack X_u^2,X_v]+\lbrack X_u,X_v^2\rbrack +\lbrack X_u,X_v^2\rbrack +\alpha \lbrack X_u^2,X_v\rbrack+\\ 
        &\phantom{spacespace}+\lbrack A_u,X_u\rbrack+\lbrack A_u,X_v\rbrack +\lbrack A_v,X_u\rbrack +\lbrack X_0,A_u\rbrack\\
        &=\alpha \lbrack X_u^2,X_v\rbrack +\lbrack A_u,X_u\rbrack +\lbrack A_u,X_v\rbrack +\lbrack A_v,X_u\rbrack +\lbrack X_0,A_u\rbrack.
    \end{align*}
    Since $A_u$ and $A_v$ only involve elements of the form $\lbrack X_v,X_w\rbrack $ and $\lbrack X_u,X_w\rbrack$, where~$w\in \bX\setminus \{u,v\}$, the above expression can only be zero if $\alpha=0$.
\end{proof}

Using Theorem~\ref{admissible conditions}, an admissible vector~$\bzeta$ on~$\Gamma=(\bX,\bE)$ allows us to define a \textit{mixed graph}~$\Gamma_{\bzeta}\coloneq (\bX, \bE_{\bzeta},\bD_{\bzeta})$: \begin{align*}
    \bE_{\bzeta}&\coloneq\set{\{x,y\}}{\{x,y\}\in \bE},\\
    \bD_{\bzeta}&\coloneq\set{\{x,y\}}{(x,y)\notin \bE, \text{ and }\alpha_{\bzeta}(x,y)= 1}.
\end{align*}
Let us note that, if~$\{x,y\}$ is not an edge of~$\Gamma$ and~$\alpha_{\bzeta}(x,y)=\alpha_{\bzeta}(y,x)=0$, then neither~$(x,y)$ nor~$(y,x)$ are edges of~$\Gamma_{\bzeta}$.

This allows us to encode the presentation of a $\Delta$-graph Lie algebra in a mixed graph: 
\begin{align*}\Ll_{\Gamma,\bzeta}\coloneq \pres{X_0,X_x:\,x\in \bX}{
\begin{array}{ll}
X_0^2 = [X_v, X_w] = 0,  \{v,w\} \in \bE_\bzeta & \\[6pt]
[X_0, X_x] = X_x^2 + \displaystyle\sum_{\{x,y\} \in \bD_\bzeta} [X_x, X_y], & x \in \bX
\end{array}
}_{\text{$2$-restr}}\end{align*}

\begin{defi}\label{twisted graph algebra}
    We define the \textit{commutative} graded algebra~$A_{\Gamma,\bzeta}\coloneq \bigoplus_{n\in \NN} A_{\bzeta,n}$ over~$\F_2$ by degree-$1$ generators~$\chi_0$,$\{\chi_x\}_{x\in \bX}$ and relations:
    \begin{align*}
        \chi_u\cup \chi_v+\chi_u^2=0&, \text{ for } (u,v)\in \bD_{\bzeta},
        \\ 
        \chi_u \cup \chi_v=0&, \text{ for } u\neq v,\,\{u,v\}\notin \bE_{\bzeta},\text{ and } (u,v),(v,u)\notin\bD_\bzeta,\\ \qquad \chi_0\cup \chi_x+\chi_x^2=0&, \text{ for }x\in \bX.
    \end{align*}
\end{defi}

\subsection{Edgeless graphs and~$\Delta_0$-RAAGs}\label{delta_0-free}
In this subsection, we show that if~$\Gamma$ is edgeless, then for every admissible vector~$\bz$ over~$\Gamma$, we have:
$$G_{\Gamma,\bz}\simeq G_{\Gamma, \bz_0}.$$
For this purpose, we start by a study on Lie algebras.

\begin{lemm}\label{lemm partial order}
    Let~$\bzeta\coloneq (\zeta_x)_{x\in \bX}$ be an admissible vector on an edgeless graph~$\Gamma\coloneq (\bX,\bE)$. Write~$\zeta_x\coloneq \sum_{v\in \bX}\alpha_{\bzeta}(x,v)X_v$, for every~$x\in \bX$. Let~$u,v,w\in \bX$ be distinct vertices. Then: 
    \begin{enumerate}
    \item[$(i)$] $\alpha_{\bzeta}(u,v)\alpha_{\bzeta}(v,u)=0$.
    \item[$(ii)$] If $\alpha_{\bzeta}(u,v)=\alpha_{\bzeta}(u,w)=1$, then $\alpha_{\bzeta}(v,w)+\alpha_\bzeta(w,v)=1$.
    \item[$(iii)$]  If $\alpha_\bzeta(u,v)=\alpha_\bzeta(v,w)=1$, then $\alpha_\bzeta(u,w)=1$. 
    \end{enumerate}
\end{lemm}
\begin{proof}
The first point is a special case of Theorem~\ref{admissible conditions}.
 For the rest of the proof, we fix three vertices~$u,v$ and~$w$ in $\bX$. Let $I$ be the restricted ideal of $\Ll_{\Gamma,\bzeta}$ generated by $X_a$, for~$a$ in $\bX$  and different from $u,v$ and~$w$. Let us recall that~$\Ll_{\Gamma}$ is the free Lie algebra on~$\bX$.

    


    We prove $(ii)$. 
    We introduce~$\alpha\coloneq \alpha_{\bzeta}(v,w)$ and~$\bar\alpha\coloneq \alpha_{\bzeta}(w,v)$. We can write the following expressions for the values of $\delta_\bzeta$: \begin{enumerate}
    \item $\delta_\bzeta(X_u)=X_u^2+[X_u,X_v+X_w]+A_u$, \item $\delta_\bzeta(X_v)=X_v^2+\alpha[X_v,X_w]+A_v$, \item $\delta_\bzeta(X_w)=X_w^2+\bar\alpha[X_v,X_w]+A_w$, \end{enumerate}
    where $\alpha\bar\alpha=0$ and $A_u,A_v,A_w\in I$.
    Hence, performing the computations mod $I$,
    \begin{multline*}
        \delta_\bzeta^2(X_u)\equiv [X_u,\delta_\bzeta(X_u)]+\delta_\bzeta([X_u,X_v])
        +\delta_\bzeta([X_u,X_w]\equiv\\
        \equiv [X_u,[X_u,X_v]]+[X_u,[X_u,X_w]]+[X_u^2,X_v]+[X_u,X_v^2]+
        \\ [[X_u,X_w],X_v]+[X_u,X_v^2+\alpha[X_v,X_w]]+\dots\\
        \equiv (1+\alpha+\bar\alpha)[X_u,[X_v,X_w]] \pmod{I}
    \end{multline*}
   Since $\delta_\bzeta^2(X_u)=0$, we deduce that $\alpha+\bar\alpha=1$.

    We now prove~$(iii)$. As in $(ii)$, we perform the computations mod $I$. We define~$\alpha\coloneq \alpha_{\bzeta}(u,w)$ and~$\bar{\alpha}\coloneq \alpha_{\bzeta}(w,u)$. We show~$\alpha=1$.

    Let $\delta_\bzeta(X_u)\equiv X_u^2+[X_u,X_v]+\alpha [X_u,X_w]\pmod{I}$, $\delta_\bzeta(X_v)\equiv X_v^2+[X_v,X_w]\pmod{I}$, and $\delta(X_w)\equiv X_w^2+\bar\alpha[X_w,X_u]\pmod{I}$, where $\alpha\bar\alpha=0$. 
One has 
    \begin{align*}
        &\delta_\bzeta^2(X_u)\equiv [X_u,\delta_\bzeta(X_u)]+\delta_\bzeta[X_u,X_v]+\alpha\delta_\bzeta[X_u,X_w]\\
        &\equiv [X_u,X_u^2+[X_u,X_v]+\alpha[X_u,X_w]]+[X_u^2+[X_u,X_v]+\alpha[X_u,X_w],X_v]+[X_u,X_v^2+[X_v,X_w]]\\
        &\phantom{[u,v]+\alpha[u,w]]}   +\alpha[X_u^2+[X_u,X_v]+\alpha[X_u,X_w],X_w]+\alpha[X_u,X_w^2+\bar\alpha [X_u,X_w]] \pmod{I}
    \end{align*}
    Since $\alpha^2=\alpha$, and by Jacobi $\alpha([[X_u,X_v],X_w]+[[X_u,X_w],X_v])=\alpha[[X_v,X_w],X_u]$, we infer: 
    $$0=\delta_{\bzeta}^2(X_u)=(1+\alpha)[X_u,[X_v,X_w]].$$ 
    Hence $1+\alpha=0$. 
\end{proof}

\begin{defi}
Let~$\bzeta$ be an admissible vector on an edgeless graph~$\Gamma$. We define the following order on $\bX$. If $v,w\in \bX$, then we set $v<_\bzeta w$ iff $\alpha_\bzeta(v,w)=1$.
\end{defi}

\begin{rema}
By definition, $\delta_{\bzeta}(X_v)=X_v^2+\sum_{w\geq_{\bzeta} v}[X_v,X_w]$.  
\end{rema}

\begin{coro}
    The relation~$<_\bzeta$ is a strict partial order.
\end{coro}

\begin{proof}
    This is a direct consequence from Lemma~\ref{lemm partial order}.
\end{proof}
We first prove the following Lie theoretic result. 
\begin{prop}\label{Free Lie iso}
    Let $\Gamma$ be an edgeless graph, and let $\bzeta$ be an admissible vector. Then, $\Ll_{\Gamma,\bzeta}\simeq \Ll_{\Gamma,\bzeta_0}$. 
\end{prop}
\begin{proof}
We may assume that $\zeta_x$ has zero component along $X_x$. Indeed, the vector $\bzeta'$ defined by $\zeta'_y=\zeta_y$ for $y\in \bX\setminus\{x\}$ and $\zeta_x'=\zeta_x+X_x$ is admissible. 

    Consider the partial order $<_\bzeta$ associated with $\bzeta$. 
    Let $\phi\colon \Ll_{\Gamma,\bzeta_0}\to \Ll_{\Gamma,\bzeta}$ be obtained by extending to a Lie homomorphism the map defined by $\phi(X_0)=X_0$, and on vertices $v\in \bX$ by \[\phi(X_v)=\sum_{w\geq_\bzeta v}X_w=X_v+\zeta_v\]

    This map is well defined as the following two expressions are equal by Lemma~\ref{lemm partial order}:
    \begin{align*}
        [\phi(X_0),\phi(X_v)]=&\left[X_0,\sum_{w\geq_\bzeta v}X_w\right]=\sum_{w\geq_\bzeta v}\left(X_w^2+\sum_{u>_\bzeta w}[X_u,X_w]\right)=\sum_{w\geq_\bzeta v}X_w^2+\sum_{u>_\bzeta w\geq_\bzeta v}[X_u,X_w], \\
        \phi(X_v)^2=&\left(\sum_{w\geq_\bzeta v} X_w\right)^2=\sum_{w\geq_\bzeta v} X_w^2+\sum_{u>_\bzeta w\geq_\bzeta v}[X_u,X_w]
    \end{align*}

    Furthermore, we order~$\bX$ by~$\geq_\bzeta$, and we consider the matrix~$M_{\bzeta}$ in~$\mathbb{M}_{\bX\times \bX}(\F_2)$ defined, for~$x,u,v\in \bX$ and~$u\neq v$, by:
    $$(M_{\bzeta})_{x,x}=1, \quad \text{and} \quad (M_{\bzeta})_{u,v}=\alpha_\bzeta(u,v).$$
    We note that this matrix is upper triangular with all diagonal entries equal to $1$. Thus it is invertible. This allows us to conclude that~$\phi$ is an isomorphism.
\end{proof}

\begin{lemm}\label{lemm inversion}
    Let~$\bz\coloneq(z_x)_{x\in \bX}\in G_\Gamma^\bX$ be an admissible vector on an edgeless graph~$\Gamma$. For every~$x\in \bX$, we have:
    $$z_x^{\tau_0}=z_x^{-1}.$$
    
    \begin{proof}
    Since $\tau_0$ is an involution, we deduce that for every vertex $x\in \bX$: \[[\tau_x,z_xz_x^{\tau_0}]=1.\]
    Furthermore $G_{\Gamma}$ is a free group. Thus the centralizer $C_{G_\Gamma}(\tau_x)$ is the pro-$2$ group generated by~$\tau_x$. Hence $z_x^{\tau_0}=z_x^{-1}\tau_{x}^n$ for some $n\in \Z_2$. Now, \begin{align*}
        z_x=z_x^{\tau_0^2}&=\left(z_x^{-1}\tau_x^n\right)^{\tau_0}=\\
        &=\left(z_x^{-1}\tau_x^n\right)^{-1}z_x^{-1}\tau_x^{-n}z_x=\\
        &=\tau_x^{-n}z_xz_x^{-1}\tau_x^{-n}z_x=\tau_x^{-2n}z_x
    \end{align*} Thus~$n=0$ so~$z_x^{\tau_0}=z_x^{-1}$.
    \end{proof}
\end{lemm}

\begin{theo}\label{iso free}
    If $\bz $ is an admissible vector on an edgeless graph $\Gamma$, then there is a natural isomorphism $G_{\Gamma,\bz}\cong G_{\Gamma,\bz_0}$.
\end{theo}

\begin{proof}
    Up to a change of $\bz$, we can suppose that $\varepsilon (z_x)$ has no component along $X_x$.  Indeed, for $x\in\bX$, let $z_x'=\tau_x^{-m_x}z_x$, where $m_x\in \Z_2$ is the coefficient of $\tau_x$ in the image of $z_x$ inside the abelianization $G_\Gamma^{\text{ab}}$. 
    Then, the associated map $\delta_{\bz'}$ equals $\delta_\bz$, and $\varepsilon (z_x')$ has no component along $X_x$.

    Put
    \[\varPsi\colon G_{\Gamma,\bz_0}\to G_{\Gamma, \bz}, \quad \tau_x\mapsto \tau_x z_x, \quad \tau_0\mapsto \tau_0.\]
    
    From Lemma~\ref{lemm inversion}, we have:
    $$\tau_0(\tau_{x}z_x)\tau_0=z_x^{-1}\tau_x^{-1}z_x(\tau_0z_x\tau_0)=z_x^{-1}\tau_x^{-1}z_xz_x^{-1}=z_x^{-1}\tau_x^{-1}=(\tau_xz_x)^{-1}.$$
    Thus~$\varPsi$ is well defined. Furthermore, for every~$v\in \bX$:
    $$\tau_v z_v\equiv X_v+\sum_{w\in \bX} \alpha_{vw}X_w\equiv \sum_{w\geq v}X_w\equiv \phi(X_v) \pmod{G_{\Gamma, \bz,2}},$$
    with~$\phi$ the isomorphism defined in Proposition~\ref{Free Lie iso}.
    Therefore, the graded isomorphism~$\grad(\varPsi)$ associated with the filtered morphism~$\varPsi$ equals~$\phi$. Hence~$\grad(\varPsi)$ is an isomorphism. Thus, from~\cite[Chapitre I, Corollaire~$2.3.14$]{lazard}, the morphism~$\varPsi$ is an isomorphism.
\end{proof}

\section{Cohomology of~\texorpdfstring{$\Delta_0$}{Delta0}-RAAGs and applications}
This section has two purposes. First, we show that~$\Delta$-RAAGs have the Koszul property, which allows us to compute their cohomology algebras. As an application, we show that~$\Delta_0$-RAAGs have the strong Massey vanishing property.

\subsection{Koszulity and cohomology}
To begin with, we show that every~$\Delta$-graph Lie algebra is Koszul.

    We recall that an admissible vector~$\bzeta$ on~$\Gamma$ defines a derivation of degree~$1$, $\delta_{\bzeta}(X_0)\colon \Ll_\Gamma \to \Ll_\Gamma; X_x\mapsto \lbrack X_x, \zeta_x\rbrack+X_x^2$. Thus, we can form the split extension of the rank-$1$ free abelian restricted Lie algebra $\gen{\hat X_0}$ by $\Ll_\Gamma$, that is, \[\hat{\Ll}_{\Gamma, {\bzeta}}\coloneq \Ll_\Gamma\rtimes _{\delta_\bzeta(X_0)}\gen{\hat X_0}\] 
    This is the~$2$-restricted Lie algebra presented by:
\[\pres{\hat X_0,X_u:\, u\in \bX}{[\hat X_0,X_u]+\delta_{\bzeta}(\hat X_0)(X_u)=[X_v,X_w]=0:\, u\in \bX,\, \{v,w\}\in \bf E}_{\text{$2$-restr}}\]
    It follows that the $\Delta$-graph Lie algebra $\Ll_{\Gamma,{\bzeta}}$ is the quotient of $\hat{\Ll}_{\Gamma,{\bzeta}}$ by the restricted ideal generated by $\hat X_0^2$. 

\begin{theo}\label{thm:koszQuot}
    Let $\Ll$ be a Koszul $2$-restricted graded Lie algebra of characteristic $2$, and let~$\hat X_0\in \Ll$ be a torsion-free element of degree $1$, that is, $\hat X_0^{2^n}\neq 0$, $\forall n\geq 1$. If $\hat X_0^2$ is central in $\Ll$, then $\Ll/(\hat X_0^2)$ is Koszul. 
\end{theo}

\begin{proof}
    The above result, in a more general version concerning associative algebras, is contained in \cite[\S2 Cor. $6.3$]{pp}.
\end{proof}

\begin{rema}
For the convenience of the reader, we give a complete proof of Theorem~\ref{thm:koszQuot} in this remark.

    Let $\A$ be the restricted ideal of $\Ll$ generated by the element $\hat X_0^2$, and consider the Lyndon-Hochschild-Serre Spectral Sequence of the (central) extension $0\to \A\to \Ll\to \bar{\Ll}\to 0$, namely, $E_2^{pq}=H^p(\bar\Ll,H^q(\A))\simeq H^p(\bar\Ll)\otimes _k H^q(\A)\implies H^{p+q}(\Ll)$.

    Since $\A$ is the free restricted Lie algebra on a single generator of degree $2$, the (first quadrant) spectral sequence $E^{pq}_2=H^p(\bar{\Ll},H^q(\A))$ is concentrated on the first two rows $q=0$ and $q=1$, whence $E_3^{p,q}=E_\infty^{p,q}$. 

    Recall that, if $\mathcal M$ is a graded Lie algebra, the internal degree of the cohomology of a graded $\mathcal M$-module $M$ is defined as $H^i(\mathcal M,M)_{-j}=H^{i,j}(\mathcal M,M)$. 
    In particular, $H^1(\A)=\F_2[2]$, and hence $(E_2^{p,1})_{-j}=(H^p({\bar{\Ll}},H^1(\A)))_{-j}=H^{p,j-2}({\bar{\Ll}})$. 

    Now, since $\Ll$ is a Koszul Lie algebra, if $s\neq p+q$, then $H^{p+q,s}(\Ll)=0$, and hence $(E_3^{p,q})_{-s}=0$. 

    This means that, for $s\neq p+1$, the homogeneous component of degree $-s$ of the differential $d_2^{p-1,1}$
    \[(E_2^{p-1,1})_{-s}=H^{p-1,s-2}({\bar{\Ll}})\to (E_2^{p+1,0})_{-s}=H^{p+1,s}({\bar{\Ll}})\]
    is surjective. 

    Clearly, for $0\leq i\leq 2$, $H^i({\bar{\Ll}})=H^{i,i}({\bar{\Ll}})$. Suppose by induction that ${\bar{\Ll}}$ is $n$-Koszul for some $n\geq 2$, namely one has $H^i({\bar{\Ll}})=H^{i,i}({\bar{\Ll}})$ for all $0\leq i\leq n$.

    If $s\neq n+1$, then the map $H^{n-1,s-2}({\bar{\Ll}})\to H^{n+1,s}({\bar{\Ll}})$ is surjective; but $s-2\neq n-1$, and hence $H^{n-1,s-2}({\bar{\Ll}})=0$ by induction, proving that ${\bar{\Ll}}$ is $(n+1)$-Koszul.
\end{rema}

\begin{coro}
    Let ${\bzeta}$ be an admissible vector on~$\Gamma$. Then~$\Ll_{\Gamma,\bzeta}$ is Koszul.
\end{coro}
\begin{proof}
    The restricted Lie algebra $\hat{\Ll}_{\Gamma, \bzeta} \coloneq \Ll_{\Gamma}\rtimes_{\delta_\bzeta(X_0)}\gen{\hat X_0}$ is Koszul by~\cite[Lem. 2.2]{sb_kosz}. 
    We note that~$0={\rm ad}(\hat X_0)\circ {\rm ad}(\hat X_0)={\rm ad}(\hat X_0^2)$. Thus $\delta_{\bzeta}( X_0)\coloneq {\rm ad}(\hat X_0)$ has order two, and so $\hat X_0^2$ is a central element.
    Therefore, from Theorem~\ref{thm:koszQuot}, the algebra~$\Ll_{{\Gamma,\bzeta}}\simeq \hat{\Ll}_{\Gamma,\bzeta}/(\hat X_0^2)$ is Koszul.
\end{proof}

As an application, we deduce:

\begin{prop}\label{cohomology Delta-RAAG}
Let $\bzeta$ be an admissible vector on~$\Gamma$. Then \[H^\bullet(\Ll_{\Gamma,\bzeta},\F_2)\simeq A_{\Gamma,\bzeta},\] where $A_{\Gamma,\bzeta}$ is defined in Definition~\ref{twisted graph algebra}.
\end{prop}
\begin{proof}
    An easy computation shows that the quadratic dual of the associative algebra 

    \begin{equation*}
        \mathcal{U}(\Ll_{\Gamma,\bzeta})=\pres{X_0,X_u:\, u\in \bX}{
        \begin{array}{cc}
            X_0^2=[X_0,X_u]+[X_u,\zeta_u]+X_u^2=0: & u\in \bX \\
            {[X_v,X_w]=0:} & {\{v,w\}\in \bE}
        \end{array}
        }_{\F_2-\text{assoc}}
    \end{equation*}
    is precisely the algebra $A_{\Gamma,\bzeta}$, where $(\chi_u)_{u\in \bX}$ is the dual basis of $(X_u)_{u\in \bX}$, i.e.,~$\chi_u(X_v)=\delta_{uv}$.
\end{proof}

\begin{theo}\label{coho of Delta-RAAGs2}
    Let~$G_{\Gamma, \bz}$ be a~$\Delta$-RAAG. Then~$G_{\Gamma,\bz}$ has the Koszul property. Consequently, the algebra~$H^\bullet(G_{\Gamma,\bz})$ is Koszul and is isomorphic to the algebra~$A_{\Gamma,\varepsilon(\bz)}$ defined in Definition~\ref{twisted graph algebra}.
    
    In particular, a minimal presentation of~$G_{\Gamma,\bz}$ is given by:
    \[ \pres{\tau_0,\tau_x:\, x\in \bX}{\tau_0^2=[\tau_v,\tau_w]=\tau_u^{\tau_0}\tau_u^{z_u}=1:\, u\in \bX,\, \{v,w\}\in \bE}_{\text{pro-}2}\]
\end{theo}

\begin{proof}
This is a direct consequence of Proposition~\ref{cohomology Delta-RAAG}, and the May spectral sequence. Moreover, we note that the minimal numbers of generators and relations are respectively
$$\dim_{\F_2}H^1(G_{\Gamma,\bz})=1+c_1(\Gamma), \quad \text{and}\quad \dim_{\F_2}H^2(G_{\Gamma,\bz})=1+c_1(\Gamma)+c_2(\Gamma),$$
\end{proof}

\begin{coro}\label{gochaDelta}
    Let~$G_{\Gamma, \bz}$ be a~$\Delta$-RAAG, then
    $$gocha(G_{\Gamma,\bz},t)=\frac{1+t}{\Gamma(-t)}, \quad \text{and} \quad H^\bullet(G_{\Gamma,\bz},t)=\frac{\Gamma (t)}{1-t}.$$
\end{coro}

\begin{proof}
    This is a direct consequence of Theorem~\ref{coho of Delta-RAAGs2}.
\end{proof}

\subsection{The strong Massey vanishing property}
Let us quickly recall the strong Massey vanishing property. This definition works for any prime~$p$, but our results only deal with~$p=2$. For an integer~$n$, we denote by~$\mathbb{U}_{n+1}$ the set of unipotent matrices over~$\F_p$, i.e.\ the set of upper triangular matrices with one on the diagonal. Let~$G$ be a pro-$p$ group. If~$\rho\colon G\to \mathbb{U}_{n+1}$ is a morphism, we denote by~$\rho_{i,j}\colon G\to \F_p$, for~$1\leq i,j\leq n+1$ the map defined by~$\rho_{i,j}(g)\coloneq (\rho(g))_{i,j}$ for every~$g$ in~$G$. Note that for every~$1\leq i \leq n$, the map~$\rho_{i,i+1}\colon G \to \F_p$ is a morphism, so an element of~$H^1(G)$.

\begin{defi}[Strong Massey vanishing property]\label{defi strong}
    Let $n$ be a positive integer. Let $\alpha$ be a family of characters~$\alpha\coloneq \{\alpha_i\colon G \to \F_p\}_{i=1}^n$ in $H^1(G)^n$ satisfying $\alpha_i\cup \alpha_{i+1}=0$. We say that a pro-$p$ group $G$ satisfies the strong Massey vanishing property if for every~$n$ and~$\alpha$, there exists a morphism $\rho\colon G \to \mathbb{U}_{n+1}$ such that for every~$g$ in $G$, we have
$$\rho_{i,i+1}(g)\coloneq \rho(g)_{i,i+1}= \alpha_i(g).$$
\end{defi}

We show here:
\begin{theo}[Strong Massey vanishing]\label{strong Massey}
    Assume that~$G$ is a~$\Delta_0$-RAAG. Then~$G$ satisfies the strong Massey vanishing property.
\end{theo}

\begin{rema}
    If~$G$ is pro-$p$ RAAG, the first author together with Cassella and Quadrelli proved in~\cite[Theorem~$1.1$]{sb_cq} that~$G$ satisfies the strong Massey vanishing property. The proof of Theorem~\ref{strong Massey} follows the same strategy.
\end{rema}

\begin{proof}[Proof of Theorem~\ref{strong Massey}]
    Let $\alpha_i=a_{0i}\chi_0+\sum_{x\in \bX}a_{xi}\chi_x$ ($1\leq i\leq n)$ be characters of $G$ with~$\alpha_i\cup \alpha_{i+1}=0$. 
    We get, for $1\leq j\leq n-1$,
    \begin{enumerate}
        \item $a_{0j}a_{0,j+1}=0$;
        \item $a_{xj}a_{x,j+1}+a_{0j}a_{x,j+1}+a_{xj}a_{0,j+1}=0$ for all $x\in \bX$;
        \item $a_{uj}a_{v,j+1}+a_{vj}a_{u,j+1}=0$ for all $\{u,v\}\in \bE$.
    \end{enumerate}
    Put \[N_0=\sum_{i=1}^na_{0i}E_{i,i+1},\] where $(E_{ij})$ are the elementary matrices, satisfying $E_{ij}E_{kl}=\delta_{jk}E_{il}$, and 
    \[A_x\coloneq\sum_{i=1}^na_{xi}E_{i,i+1},\quad B_x\coloneq \sum_{i=1}^nb_{xi}E_{i,i+1},\quad C_x\coloneq\sum_{i=1}^{n-1}c_{xi}E_{i,i+2}\]
    with $b_{xi}\coloneq a_{0i}+a_{xi}$, and $c_{xi}\coloneq a_{0i}a_{x,i+1}$. 

    For \[\rho(\tau_0)=T\coloneq I+N_0,\quad\ \rho(\tau_x)= S_x\coloneq I+A_x+C_x\]
    we deduce that \[T(I+B_x)=I+N_0+B_x+N_0B_x=I+A_x+C_x=S_x\]
    and that $\rho$ extends uniquely to a continuous homomorphism $\rho:G\to \mathbb U_{n+1}$, and $\rho_{i,i+1}=\alpha_i$.
\end{proof}

\section{Threshold graphs and absolute Galois groups}
A threshold graph is a graph not containing the square~$C_4$, the path with four vertices~$P_4$, and two disjoint edges~$2K_2$ as induced subgraphs. By \cite[Theorem~$1.2.4$]{threshold}, a finite graph is threshold if and only if it can be obtained starting from the empty graph by performing joins or disjoint unions with single vertex graphs.

In this section, we first show that~$\Delta_0$-RAAGs, which are pro-$2$ maximal quotients of absolute Galois groups, have underlying threshold graphs. Then we give a binary representation of threshold graphs, in order to generate several absolute Galois groups. This gives us new insights on the computations of Poincaré series.

\subsection{Classification of~$\Delta_0$-RAAGs which are absolute Galois groups}
Recall that we denote by~$\PP$ the class of maximal pro-$2$ quotients of absolute Galois groups of formally real Pythagorean fields. By~\cite[Theorem~$2.10$]{Delta-RAAGs} or~\cite{minac1986galois}, this is the minimal class containing~$\Delta$ and that is stable by coproducts and some "special" semi-direct products by~$\Z_2$. The class~$\PP$ is also a subclass of the class of~$\Delta$-RAAGs (see~\cite[Theorem~A]{Delta-RAAGs}), and the "special" semi-direct product is described by the following. Let~$G_{\Gamma,\bz}$ be a~$\Delta$-RAAG, and write~$\Z_2\coloneq \langle \tau_{\ast}\rangle$. The "special" semi-direct product of~$\Z_2$ by~$G_{\Gamma, \bz}$ is described by~$\Z_2\rtimes_{i_1} G_{\Gamma, \bz}$, where~$i_1\colon G_{\Gamma,\bz}\to {\rm Aut}(\Z_2)$ is defined by:
$$i_1(\tau_0)(\tau_{\ast})=\tau_{\ast}^{-1}, \quad \text{and}\quad i_1(\tau_x)(\tau_{\ast})=\tau_\ast \text{ for } x\in \bX.$$
Assume that~$\ast$ is a vertex of~$\Gamma$, and let us consider~$\Gamma'\coloneq (\bX',\bE')$ a subgraph of~$\Gamma$ not containing the vertex~$\ast$. If~$\bz\coloneq (z_x)_{x\in \bX'}$ is a vector in~$G_{\Gamma'}^{\bX'}$, we define~$\bz\times \tau_{\ast}\coloneq (z_x\tau_{\ast})_{x\in \bX'}$ in~$G_\Gamma^{\bX'}$.
\begin{theo}\label{structure graphs}
    Let~$\bz_1$ and~$\bz_2$ be two admissible vectors for~$\Gamma_1$ and~$\Gamma_2$, respectively. Then,  
    \begin{enumerate}
        \item The vector $\bz_1'\coloneq(\bz_1,1)$ is admissible for the cone graph $\Gamma'\coloneq\Gamma_1\nabla \{\ast\}$;
        \item The vector $\bz\coloneq (\bz_1,\bz_2\times \tau_\ast,1)$ is admissible for the disjoint union $\Gamma\coloneq \Gamma_1\amalg\Gamma_2\amalg\{\ast\}$.
    \end{enumerate}
    Furthermore, we have:
    $$G_{\Gamma', \bz'}\simeq \Z_2\rtimes_{i_1}G_{\Gamma_1,\bz_1} , \quad \text{and} \quad G_{\Gamma, \bz}\simeq G_{\Gamma_1,\bz_1}\amalg G_{\Gamma_2,\bz_2}.$$

    As a consequence, the class~$\PP$ is a subclass of the~$\Delta$-RAAGs.
\end{theo}

\begin{proof}
    This is~\cite[Proposition~$2.11$ and Theorem~$2.13$]{Delta-RAAGs}.
\end{proof}

We denote by~$\PP_0$ the intersection of the class~$\PP$ and the class of~$\Delta_0$-RAAGs. In this subsection, we show that the class of underlying graphs of~$\PP_0$, that we denote by~$\Gr(\PP_0)$, is precisely the set of threshold graphs. By Lemma~\ref{unique graph}, the set~$\Gr(\PP_0)$ is well-defined.

First, we have:
\begin{coro}\label{cor:threshold<graph}
    Every threshold graph is in~$\Gr(\PP_0)$.
\end{coro}

\begin{proof}
From Theorem~\ref{structure graphs}, we see that the class~$\Gr(\PP_0)$ is stable under disjoint unions and joins with a single vertex graph. In fact, the former corresponds to free products with $\Delta$, while the latter to "special" semi-direct products with $\Z_2$. We conclude using~\cite[Theorem~$1.2.4$]{threshold}.
\end{proof}

We can finally prove the main result of this subsection. 

\begin{theo}\label{pyth delta_0}
    Let $\Gamma$ be a finite undirected graph. Then, the following assertions are equivalent:
    
    $(i)$ The $\Delta_0$-RAAG $G_{\Gamma,\bz_0}$ is the maximal pro-$2$ quotient of an absolute Galois group of a field of characteristic different from~$2$ and of finite type.
    
    $(ii)$ The graph~ $\Gamma$ is a threshold graph. 
\end{theo}
\begin{proof}
    If $\Gamma$ is a threshold graph, Corollary~\ref{cor:threshold<graph} shows that $G_{\Gamma,\bz_0}$ belongs to $\mathcal P_0$. Thus, we showed $(ii)$ implies $(i)$.

    Let us show that~$(i)$ implies~$(ii)$. We assume that $\Gamma$ is not a threshold graph. Thus, it contains an induced subgraph~$\Lambda$ either of the form $C_4$, $P_4$, or $2K_2$. We note that~$G_{\Lambda,\bz_0}$ is a closed subgroup of~$G_{\Gamma,\bz_0}$. 
    
    If $\Lambda$ is the square graph $C_4$ or the path graph $P_4$, then \cite[Theorem~$1.2$]{ilirPavel} shows that $G_{\Lambda}$ cannot be a maximal pro-$2$ quotient of an absolute Galois group. Thus~$G_{\Gamma,\bz _0}$ is not in $\mathcal P_0$.

    On the other hand, if $\Lambda=2K_2$ is the disjoint union of two edges, then \cite[Theorem~B or Example~$2.17$]{Delta-RAAGs} shows that~$G_{\Lambda,\bz_0}$ is not a maximal pro-$2$ quotient of an absolute Galois group. Thus~$G_{\Gamma,\bz_0}$ is not in~$\PP_0$.
\end{proof}






\subsection{Binary representations of threshold graphs}\label{bin rep}

We finish this section by giving a characterization of groups in~$\PP_0$ using binary representation. We denote by~$W(0,1)^\ast$ the union of the zero word~$0$ and the set of finite words with letters in~$\{0,1\}$ and starting by the letter~$1$.

\begin{defi}[Binary representations of threshold graphs]
    We denote by~$\Gamma(0)$ the empty graph, and~$\Gamma(1)$ the graph with one vertex. 
    Inductively, for a nonzero word~$a\coloneq 1a_1\dots a_n$ in~$W(0,1)^\ast$, we define the graph~$\Gamma(a)$ by:
    $$\Gamma(1a_1\dots a_{n-1}0)=\Gamma(1a_1\dots a_{n-1})\amalg \Gamma(1),\quad \text{and}\quad \Gamma(1a_1\dots a_{n-1}1)=\Gamma(1a_1\dots a_{n-1})\nabla \Gamma(1).$$
    We denote by~$\Gamma(a,t)$ the clique polynomial of~$\Gamma(a)$.
\end{defi}

\begin{prop}
    If~$\Gamma$ is a threshold graph, then there exists a word~$a_\Gamma$ in~$W(0,1)^\ast$ such that~$\Gamma=\Gamma(a_\Gamma)$. Conversely, for any~$a\in W(0,1)^\ast$, the graph~$\Gamma(a)$ is a threshold graph.
\end{prop}

\begin{proof}
    This follows from~\cite[Theorem~$1.2.4$]{threshold}.
\end{proof}

\begin{coro}
    Let~$\Gamma$ be a nonempty threshold graph, and~$a_\Gamma=1a_1\dots a_n$ be the associated word. Then:
    $$\Gamma(t)=(1+t)^{1+\sum_{i=1}^n a_i}+t\sum_{i \text{ such that }a_i=0}(1+t)^{\sum_{i<j\leq n}a_j}.$$
\end{coro}

\begin{proof}
    The proof is done by induction on the length~$n$ of~$a_\Gamma\coloneq 1a_1\dots a_n$.
    First, for~$a_\Gamma=1$, we have~$\Gamma(1,t)=(1+t)$.

    Now, we write~$a_\Gamma=1a_1\dots a_n$. Then, we distinguish two cases:

    $(i)$ If~$a_n=0$, we have:
    \begin{align*}\Gamma(1a_1\dots a_{n-1}0,t)&=\Gamma(1a_1\dots a_{n-1},t)+t=\\
    &=(1+t)^{1+\sum_{i=1}^{n-1} a_i}+t\sum_{1\leq i\leq n-1:a_i=0}(1+t)^{\sum_{j>i}a_j}+t(1+t)^0.\end{align*}

    $(ii)$ We have:
    \begin{align*}\Gamma(1a_1\dots a_{n-1} 1,t)&=\Gamma(1a_1\dots a_{n-1},t)\times (1+t)=\\
    &=(1+t)^{1+1+\sum_{i=1}^{n-1} a_i}+t\sum_{1\leq i\leq n-1:a_i=0}(1+t)^{1+\sum_{i<j\leq n-1}a_j}.\end{align*}

    This allows us to conclude that:
    $$\Gamma(1a_1a_2\dots a_n, t)=(1+t)^{1+\sum_{i=1}^n a_i}+t\sum_{i:a_i=0}(1+t)^{\sum_{i<j\leq n}a_j}.$$
\end{proof}


\subsection{Numerical example}

    Let us consider the~$\Delta_0$-RAAG~$G_{\Gamma,\bz_0}$ with defining graph~$\Gamma$:

    \vspace{0.1cm}
     \centering{\begin{tikzpicture}[
    vertex/.style={circle, fill=black, inner sep=1.5pt},
    edge/.style={thick}
]
    \node[vertex, label=below:$x_1$] (x1) at (3,0) {};
    \node[vertex, label=below:$x_3$] (x3) at (2,0) {};
    \node[vertex, label=above:$x_2$] (x2) at (3,1.3) {};
    \node[vertex, label=below:$x_4$] (x4) at (4,0) {};

    \draw[edge] (x2) -- (x3);
    \draw[edge] (x2) -- (x4);
\end{tikzpicture}
}

\justifying 

Then~$G_{\Gamma,\bz_0}$ is a maximal pro-$2$ quotient of an absolute Galois group, and we have:
    \[G_{\Gamma, \bz_0}=(\Z_2\amalg(\Z_2\times (\Z_2\amalg\Z_2)))\rtimes_u \Delta \simeq \Delta \amalg \left\lbrack \Z_2\rtimes_v(\Delta\amalg \Delta \amalg \Delta)\right\rbrack,\]
where~$u$ inverts a natural set of generators of~$\Z_2\amalg (\Z_2\times (\Z_2\coprod \Z_2))$ and~$v(a_1), v(a_2),v(a_3)$ invert~$\Z_2$ for~$a_1,a_2,a_3$ the involutions defining~$\Delta\amalg\Delta\amalg\Delta$.

Following the notations of the subsection~\ref{bin rep}, the binary representation of~$\Gamma$ is~$a_\Gamma=1010$. We recover the expression of the clique polynomial:
$$\Gamma(t)=(1+t)^2+t(1+t)+t=1+4t+2t^2.$$

\section{Generalities on right angled Artin \& Coxeter groups}
Let~$\Gamma\coloneq (\bX, \bE)$ be an undirected graph, and let~$\Gamma\bDelta$ be the pro-$2$ RACG with underlying graph~$\Gamma$, that is, the graph product of the system of finite groups $\bDelta=(\Delta)_{x\in \bX}$. We start by recalling the following result.

\begin{prop}\label{cohomology Coxeter}
    The group~$\Gamma \bDelta$ has the Koszul and the strong Massey vanishing properties. Furthermore, the cohomology algebra~$H^\bullet(\Gamma \bDelta)$ is presented by generators~$\set{\chi_x}{x\in \bX}$ and relations:
    \[\chi_u\cup \chi_v=0, \chi_a\cup \chi_b+\chi_b\cup \chi_a=0,\,\text{where } u\neq v,\,\{u,v\}\notin \bE, a,b\in \bX.\]
    Finally, we have:
    $$gocha(\Gamma \bDelta,t)=\Gamma\left(\frac{-t}{1+t}\right)^{-1} \quad \text{and} \quad H^\bullet(\Gamma \bDelta,t)=\Gamma\left(\frac{t}{1-t}\right).$$
\end{prop}

\begin{proof}
From \cite[Proposition~$1$]{hamza2026filtrations} (see also~\cite{sb_traags}), the group~$\Gamma\bDelta$ has the Koszul property and the above presentation.


    Let us now compute~$gocha(\Gamma\bDelta,t)$ and~$H^\bullet(\Gamma\bDelta,t)$. Note that~$H^\bullet(\Delta,t)=\frac{1}{1-t}=\sum_{m\geq 0}t^m$. In the proof of~\cite[Proposition~$3.4$]{hamza2026filtrations}, it was shown that:
    $$H^{\bullet}(\Gamma\bDelta,t)=1+\sum_{m\geq 1}c_m(\Gamma)\left(\frac{1}{1-t}-1\right)^m=1+\sum_{m\geq 1}c_m(\Gamma)\left(\frac{t}{1-t}\right)^m=\Gamma\left(\frac{t}{1-t}\right).$$
    We conclude, using the Koszul property, that~$gocha(\Gamma \bDelta,t)=\Gamma\left(\frac{-t}{1+t}\right)^{-1}$.
    
    We note that a basis of~$H^2(\Gamma \bDelta)$ is given by:
    $$\{\chi_x^2, \chi_u\cup \chi_v|\quad \text{for }x\in \bX, \{u,v\}\in \bE\}.$$
    Using exactly the same argument as in the proof of Theorem~\ref{strong Massey}, with $C_x=0$ and $T=I$, we conclude that~$\Gamma \bDelta$ has the strong Massey vanishing property.
\end{proof}

\subsection{$\Delta$-RAAGs which are pro-$2$ RACG}
We start this section by determining all~$\Delta$-RAAGs which are pro-$2$ RACGs.

\begin{theo}\label{Delta-RAAGs which are RACGs}
    Let~$G_{\Gamma,\bz}$ be a~$\Delta$-RAAG isomorphic to a pro-$2$ RACG~$\Gamma'\bDelta$. Then~$\Gamma$ and~$\Gamma'$ are edgeless graphs with~$d_{\Gamma'}=d_{\Gamma}+1$ and we have:
    $$G_{\Gamma,\bz}\simeq \Gamma'\bDelta\simeq G_{\Gamma,\bz_0}.$$

    Furthermore, the group~$\Gamma\bDelta$ is the maximal pro-$2$ quotient of an absolute Galois group if and only if the graph~$\Gamma$ is edgeless.
\end{theo}

\begin{proof}
    Fix~$G_{\Gamma,\bz}$ a~$\Delta$-RAAG and assume there exists~$\Gamma'$ such that~$G_{\Gamma,\bz}\simeq \Gamma'\bDelta$. We start to show that~$\Gamma'$ is an edgeless graph.

    From Theorem~\ref{filt delta} and Proposition~\ref{cohomology Coxeter}, we have the equality:
    $$\frac{\Gamma(t)}{1-t}=\Gamma'\left(\frac{t}{1-t}\right)\text{ whence } (1-t)\Gamma' \left(\frac{t}{1-t}\right) \text{ is a polynomial.}$$
    Therefore~$\Gamma'(t)$ has degree one. Thus~$\Gamma$ and~$\Gamma'$ are edgeless graphs, and we have~$d_{\Gamma'}=d_{\Gamma}+1$. 
    We conclude, from Theorem~\ref{iso free} and Kurosh subgroup Theorem (see for instance~\cite[Theorem~$2.13$]{Delta-RAAGs}), that:
    $$G_{\Gamma,\bz}\simeq G_{\Gamma,\bz_0}\simeq \Gamma'\bDelta.$$

    Assume that~$\Gamma$ is an edgeless graph, and let~$\bz$ be an admissible vector. Then from the previous result and~\cite[Theorem~$3.4$]{Delta-RAAGs}), the group~$\Gamma\bDelta$ is in~$\PP_0$.
    Using Artin-Schreier Theorem~\cite{Artin24,Artin27,MR354625}, we note that these groups are the only pro-$2$ RACG which are maximal pro-$2$ quotients of absolute Galois groups. 
\end{proof}

\begin{rema}\label{edgeless graphs and SAP}
We observe, by~\cite[Theorem~$1.2$]{DivDani}, that there exist pro-$2$ RACGs not containing open subgroups which are pro-$2$ RAAGs. Thus, there exist pro-$2$ RACGs which do not contain open subgroups in~$\PP$. 
\end{rema}

\subsection{Bloch-Kato property of pro-$2$ RACGs}
Similarly to pro-$p$ RAAGs~\cite[Theorem~$1.2$]{ilirPavel}, we show:

\begin{theo}\label{Droms->BK RACG}
    Let $\Gamma$ be a finite graph. If~$\Gamma$ is a Droms graph, then the pro-$2$ RACG~$\Gamma\bDelta$ is Bloch-Kato.
\end{theo}

\begin{proof}
The proof is done by induction on the number of vertices.

    If $\Gamma$ is a Droms graph, then there exist two Droms graphs $\Gamma_1$ and $\Gamma_2$ such that either $(i)$ the graph $\Gamma$ is connected and $\Gamma=\Gamma_1\nabla \{\ast\}$; or~$(ii)$ we have the isomorphism $\Gamma\simeq \Gamma_1\amalg \Gamma_2$.

    In case~$(i)$, we have $\Gamma\bDelta\simeq \Gamma_1\bDelta\times C_2$. Take $H$ a closed subgroup of $\Gamma_1\bDelta\times C_2$. We show that~$H$ has quadratic cohomology. If $H\cap C_2=1$, then $H$ is isomorphic to a closed subgroup of $\Gamma_1\bDelta$ which has quadratic cohomology by induction. If $H\cap C_2\neq 1$, then $H=K\times C_2$ for some closed subgroup $K$ of $\Gamma_1\bDelta$. By induction, the group~$K$ has quadratic cohomology. Thus, by K\"unneth theorem, the group $H$ also has quadratic cohomology.
    
    In the case~$(ii)$, by induction, $\Gamma\bDelta$ is the free product of Bloch-Kato pro-$2$ groups, and hence it is Bloch-Kato by \cite[Theorem~$5.2$]{BKprop}. 
\end{proof}

\begin{coro}\label{Droms and not Galois}
    Assume that~$\Gamma$ is a Droms graph. Then the pro-$2$ RACG~$\Gamma\bDelta$ has the following properties:
    \begin{enumerate}
    \item[(i)] Bloch-Kato,

    \item[(ii)] Koszul,

    \item[(iii)] Strong Massey vanishing.
    \end{enumerate}

    Furthermore, if~$\Gamma$ is not edgeless, then~$\Gamma\bDelta$ is not a maximal pro-$2$ quotient of an absolute Galois group and is not a~$\Delta$-RAAG.
\end{coro}

\begin{proof}
    This is just a recollection of all previous results.

    The assertion~$(i)$ was proven in Theorem~\ref{Droms->BK RACG}.

    The assertions~$(ii)$ and~$(iii)$ come from Proposition~\ref{cohomology Coxeter}.

The last claim comes from Theorem~\ref{Delta-RAAGs which are RACGs}.
\end{proof}

\section{RACGs and~\texorpdfstring{$\Delta_0$}{Delta0}-RAAGs}
This final section shows that~$\Delta_0$-RAAGs are open subgroups of some (pro-$2$ completions) of right angled Coxeter groups (RACG). 

\subsection{Definition of~$\Delta_0^\bX$-RAAGs}
Before showing our main result, and inspired by~\cite{DAVIS2000229}, we need to introduce~$\Delta_0^\bX$-RAAGs. These form a variant of $\Delta_0$-RAAGs, in which the distinguished involution is replaced by an involution for every vertex. 

\begin{defi}[$\Delta_0^\bX$-RAAGs]
By convention, if the graph~$\Gamma\coloneq \emptyset$ is empty, we set~$\widetilde{G}_{\emptyset}\coloneq \Delta$ and~$\widetilde{\Ll}_{\emptyset}\coloneq \F_2$. When~$\Gamma$ is not empty, we define an action~$\delta^\bX$ of the elementary abelian group~$\Delta^{\bX}\coloneq \langle \tau_{0x} \rangle_{x\in \bX}$ on~$G_\Gamma$ (resp.\ ~$\Ll_\Gamma$) by:
\begin{equation*}
    \begin{aligned}
\delta^\bX(\tau_{0y})(\tau_x)\coloneq\begin{cases}
    \tau_x^{-1}, & x=y\\
    \tau_x, & x\neq y
\end{cases} \quad \left(  \text{ resp. }  \delta^\bX (X_{0u})(X_v) \coloneq\begin{cases}
    X_v^2, & v=u\\\
    0, & v\neq u 
\end{cases} \right).
    \end{aligned}
\end{equation*}
Then we define the associated~$\Delta_0^{\bX}$-RAAGs and~$\Delta_0^{\bX}$-graph Lie algebra~$\widetilde{G}_{\Gamma}$ and~$\widetilde{\Ll}_{\Gamma}$, respectively, by:
$$\widetilde{G}_{\Gamma} \coloneq G_\Gamma \rtimes_{\delta^{\bX}}\Delta^\bX \text{ and }~\widetilde{\Ll}_{\Gamma}\coloneq \Ll_\Gamma \rtimes_{\delta^{\bX}}\Delta^{\bX},$$
where, in the second expression, $\Delta^\bX$ is endowed with trivial Lie brackets. \end{defi}

The following proposition provides a connection between~$\Delta_0$-RAAGs and~$\Delta_0^\bX$-RAAGs.

\begin{prop}\label{subgroup Delta_0^X}
    Assume~$\Gamma$ is nonempty. Then~$G_{\Gamma,\bz_0}$ is a normal open subgroup of~$\widetilde{G}_\Gamma$ of index~$2^{d_\Gamma-1}$.
\end{prop}

\begin{proof}
    There is a natural map $G_{\Gamma,\bz_0}\to \widetilde{G}_\Gamma$ induced by $\tau_x\mapsto \tau_x$ and $\tau_0\mapsto \prod_{v\in \bX}\tau_{0v}$. This map is injective on $\Delta$ and on the common subgroup $G_{\Gamma}$. Since both $G_{\Gamma,\bz_0}$ and $\widetilde{G}_{\Gamma}$ are split extensions, it follows that $G_{\Gamma,\bz_0}$ naturally embeds, as a normal subgroup, into~$\widetilde{G}_\Gamma$. Finally, we also observe that:
    $$\widetilde{G}_\Gamma/G_\Gamma\simeq \Delta^{d_\Gamma}, \quad \text{and}\quad \widetilde{G}_\Gamma/G_{\Gamma,\bz_0}\simeq \Delta^{d_\Gamma-1}.$$
\end{proof}

We also have the following results:

\begin{theo}\label{filt delta2}
    We have an isomorphism of~$\F_2$-graded Lie algebras~$\Ll(\widetilde{G}_{\Gamma})\simeq \widetilde{\Ll}_\Gamma$. Furthermore for~$n\geq 2$, we have~$\widetilde{G}_{\Gamma,n}\simeq G_{\Gamma,n}$.
    Consequently:
    $$gocha(\widetilde{G}_{\Gamma},t)=\frac{(1+t)^{d_\Gamma}}{\Gamma(-t)}.$$
\end{theo}

\begin{proof}
    The proof is very similar to Theorem~\ref{filt delta}.
\end{proof}

\subsection{Pro-$2$ RACGs which are virtually~$\Delta_0$-RAAGs}

A presentation of~$\Gamma''\bDelta$ is given by:
\[\pres{s_x, t_x}{ s_x^2=t_x^2=\lbrack s_u,s_v\rbrack=\lbrack t_a,t_b\rbrack=\lbrack s_x,t_y\rbrack=1:\, x\neq y \in \bX,\, a,b\in \bX,\, \{u,v\} \in \bE}_{\text{pro-}2}.\]
Note that the subgroup of~$\Gamma'' \bDelta$ generated by~$s_x, x\in \bX$, is isomorphic to~$\Gamma \bDelta$, and the subgroup generated by~$t_x, x\in \bX$ is isomorphic to the finite group~$\Gamma^c\bDelta\simeq \Delta^\bX$, where~$\Gamma^c$ is the complete graph on~$\bX$.


Let us start this section with the following result from graph theory:

\begin{lemm}\label{iso sec}
    The following assertions are equivalent:
    
    $(i)$ ~$\Gamma_1''\simeq \Gamma_2''$,
    
    $(ii)$ ~$\Gamma_1\simeq \Gamma_2$.
\end{lemm}

\begin{proof}
Clearly~$(ii)$ implies~$(i)$. We only need to show~$(i)$ implies~$(ii)$.

    Assume~$(i)$, i.e.\ that we have an isomorphism~$\phi\colon \Gamma_1'' \to \Gamma_2''$. We denote by~$x,x'$ the vertices in~$\bX$ and~$\bX'$ of~$\Gamma_1''$ and~$y\coloneq \phi(x)$ and~$y'\coloneq \phi(x')$. We denote by~$\mathbf{Y}$ and~$\mathbf{Y}'$ the set of vertices generated by~$y$ and~$y'$. 
    
    We note that the subgraph of~$\Gamma_2''$ generated by~$\mathbf{Y}'$ is a complete graph on~$|\bX_1|$ vertices. Therefore, by definition of~$(-)''$, the graph generated by~$\mathbf{Y}$ is~$\Gamma_2$. But, from~$\phi$, we infer that the graph generated by~$\mathbf{Y}$ is isomorphic to~$\Gamma_1$. Thus~$\Gamma_1$ is isomorphic to~$\Gamma_2$.
\end{proof}

From the rest of the section, we need to work with~$\Delta_0^{\bX}$-RAAGs introduced earlier.

\begin{theo}\label{iso Coxeter}
    There is a canonical isomorphism:
    $$\widetilde{G}_{\Gamma}\cong \Gamma''\bDelta.$$
    In particular, if~$\Gamma$ is nonempty, then~$G_{\Gamma, \bz_0}$ is an open subgroup of~$\Gamma''\bDelta$ of index~$2^{d_\Gamma-1}$.
\end{theo}

\begin{proof}
    See~\cite[Theorem]{DAVIS2000229}. We only explicitly give the morphisms.

    We define
    \begin{align*}
        \varPhi\colon \widetilde{G}_{\Gamma}\to \Gamma''\bDelta, \quad \tau_x \mapsto s_x t_x, \quad \tau_{0x}\mapsto t_x.
        \\ \varPsi \colon \Gamma''\bDelta\to \widetilde{G}_{\Gamma}, \quad s_x\mapsto \tau_x \tau_{0x}, \quad t_x\mapsto \tau_{0x}.
    \end{align*}
    These maps are well-defined and are inverses of each other. We conclude using Proposition~\ref{subgroup Delta_0^X}.
\end{proof}

\begin{coro}\label{virt BK}
    The groups~$C_4\bDelta$ and~$P_4\bDelta$ are virtually Bloch-Kato.
\end{coro}

\begin{proof}
    We note that~$C_4\simeq \Gamma_1''$ and~$P_4\simeq \Gamma_2''$, where~$\Gamma_1$ and~$\Gamma_2$ are the complete and the edgeless graphs on two vertices. Thus, from Theorem~\ref{iso Coxeter} we note that the groups~$G_{\Gamma_1,\bz_0}$ and~$G_{\Gamma_2,\bz_0}$ are open subgroups of~$C_4\bDelta$ and~$P_4\bDelta$. The groups~$G_{\Gamma_1,\bz_0}$ and~$G_{\Gamma_2,\bz_0}$ are in~$\PP$ (see for instance~\cite[Example~$2.17$]{Delta-RAAGs}), thus they have the Bloch-Kato property.
\end{proof}

\begin{coro}
    The group~$\Gamma''\bDelta\simeq \widetilde{G}_{\Gamma}$ satisfies the Koszul property.
    Furthermore, as graded-$\F_2$-Lie algebras, we have~$\Ll(\Gamma''\bDelta)\simeq \Ll(\widetilde{G}_{\Gamma})\simeq \widetilde{\Ll}_{\Gamma}$.
\end{coro}

\begin{proof}
This is a consequence of Theorems~\ref{iso Coxeter} and \ref{filt delta2}, and Proposition~\ref{cohomology Coxeter}.
\end{proof}

The last result of this subsection computes~$\Gamma''(t)$ from the clique polynomial~$\Gamma(t)$.

\begin{theo}\label{clique pol}
    Assuming that~$\Gamma$ is a nonempty finite graph, we have:
    $$\Gamma''(u)=(1+u)^{d_\Gamma}\times\Gamma \left(\frac{u}{1+u}\right).$$
\end{theo}

\begin{proof}
    Note, from~Theorems~\ref{filt delta2} and~\ref{iso Coxeter} and Proposition~\ref{cohomology Coxeter}, that we have:
    $$gocha({\Gamma''}\bDelta, t)= \Gamma''\left( \frac{-t}{1+t}\right)^{-1}=gocha(\widetilde{G}_{\Gamma},t)=\frac{(1+t)^{d_\Gamma}}{\Gamma(-t)}.$$
Therefore:
$$ \Gamma''\left( \frac{-t}{1+t} \right)= \frac{\Gamma (-t)}{(1+t)^{d_\Gamma}}$$
    A last change of variable~$t=\frac{-u}{1+u}$ and so~$u=\frac{-t}{1+t}$ leads the desired equality.
\end{proof}

\subsection{A numerical example}\label{first exemple}

    Let us consider the graph~$\Gamma$ with~$5$ vertices and~$2$ edges given by:

\begin{center}
\begin{tikzpicture}[
  scale=1.1,
  vertex/.style={circle, draw=black, fill=black, inner sep=0pt, minimum size=2mm},
  vlabel/.style={font=\small, fill=white, inner sep=1pt, rounded corners=1pt},
  main-edge/.style={black, thick}
]

  \node[vertex, label={[vlabel]above:$x_5$}] (x5) at (1.5, 3) {};
  \node[vertex, label={[vlabel]left:$x_1$}]  (x1) at (0, 2)   {};
  \node[vertex, label={[vlabel]right:$x_3$}] (x3) at (3, 2)   {};
  \node[vertex, label={[vlabel]left:$x_2$}]  (x2) at (0, 0)   {};
  \node[vertex, label={[vlabel]right:$x_4$}] (x4) at (3, 0)   {};

  \draw[main-edge] (x1) -- (x2);
  \draw[main-edge] (x3) -- (x4);
\end{tikzpicture}
\end{center}

The associated graph $\Gamma''$ is realized by the following representation (the colors have been added to ensure better readability):

\begin{center}
\begin{tikzpicture}[
  scale=1.1,
  vertex/.style={circle, draw=black, fill=black, inner sep=0pt, minimum size=2mm},
  vlabel/.style={font=\small, fill=white, inner sep=1pt, rounded corners=1pt},
  main-edge/.style={black, thick}
]

  \foreach \i in {1,...,5} {
    \node[vertex] (x\i)  at (0, {5 - \i*1.2}) {};
    \node[vertex] (xp\i) at (4.2, {5 - \i*1.2}) {};
  }

  \draw[main-edge] (x1) -- (x2);
  \draw[main-edge] (x3) -- (x4);

  \draw[edgeone] (x1) to[bend left=8]  (xp2);
  \draw[edgeone] (x1) to[bend left=12] (xp3);
  \draw[edgeone] (x1) to[bend left=16] (xp4);
  \draw[edgeone] (x1) to[bend left=20] (xp5);

  \draw[edgetwo!65, thin, densely dotted] (x2) to[bend right=8] (xp1);
  \draw[edgetwo!65, thin, densely dotted] (x2) to[bend left=8]  (xp3);
  \draw[edgetwo!65, thin, densely dotted] (x2) to[bend left=12] (xp4);
  \draw[edgetwo!65, thin, densely dotted] (x2) to[bend left=16] (xp5);

  \draw[edgethree] (x3) to[bend right=12] (xp1);
  \draw[edgethree] (x3) to[bend right=8]  (xp2);
  \draw[edgethree] (x3) to[bend left=8]   (xp4);
  \draw[edgethree] (x3) to[bend left=12]  (xp5);

  \draw[edgefour!65, thin, densely dotted] (x4) to[bend right=16] (xp1);
  \draw[edgefour!65, thin, densely dotted] (x4) to[bend right=12] (xp2);
  \draw[edgefour!65, thin, densely dotted] (x4) to[bend right=8]  (xp3);
  \draw[edgefour!65, thin, densely dotted] (x4) to[bend left=8]   (xp5);

  \draw[edgefive] (x5) to[bend right=20] (xp1);
  \draw[edgefive] (x5) to[bend right=16] (xp2);
  \draw[edgefive] (x5) to[bend right=12] (xp3);
  \draw[edgefive] (x5) to[bend right=8]  (xp4);

  \foreach \i in {1,...,4} {
    \pgfmathtruncatemacro{\next}{\i + 1}
    \foreach \j in {\next,...,5} {
      \pgfmathtruncatemacro{\diff}{\j - \i}
      \ifnum\diff=1
        \draw[main-edge] (xp\i) -- (xp\j);
      \else
        \draw[main-edge] (xp\i) to[bend left={18 + \diff*10}] (xp\j);
      \fi
    }
  }

  \foreach \i in {1,...,5} {
    \node[vlabel, left=3pt] at (x\i) {$x_{\i}$};
  }
  \node[vlabel, above right=2pt] at (xp1) {$x_1'$};
  \node[vlabel, above right=2pt] at (xp2) {$x_2'$};
  \node[vlabel, right=4pt]       at (xp3) {$x_3'$};
  \node[vlabel, below right=2pt] at (xp4) {$x_4'$};
  \node[vlabel, below right=2pt] at (xp5) {$x_5'$};

\end{tikzpicture}
\end{center}



\justifying


\subsubsection{Two groups}
From the graph~$\Gamma$, we consider two~$\Delta$-RAAGs:
$$Q\coloneq G_\Gamma \rtimes_{\bz_{0}} \Delta, \quad \text{and} \quad G\coloneq G_\Gamma \rtimes_{\bz}\Delta,$$
where~$\bz\coloneq (1,1,x_5,x_5,1)$.


Let us note, for instance from~\cite[Theorem~$2.13$]{Delta-RAAGs}, that~$G\simeq \left(\Z_2^2\rtimes_{\bz_0}\Delta \right) \amalg \left(\Z_2^2\rtimes_{\bz_0}\Delta \right)$. Therefore~$\bz$ is admissible over~$\Gamma$ and thus~$G$ is in~$\PP$. So~$G$ satisfies the Koszul and the strong Massey vanishing properties.  

By~\cite[Example~$3.5$]{Delta-RAAGs}, the group~$Q$ is not in~$\PP$, so it is not a maximal pro-$2$ quotient of an absolute Galois group. But, from Theorem~\ref{theo2}, the group~$Q$ also satisfies the Koszul and the strong Massey vanishing properties. 

\subsubsection{Numerical invariants}
By Theorem~\ref{theo1}, the group~$Q$ is an open subgroup of the pro-$2$ RACG~$\Gamma''\bDelta$ with index~$16$. Furthermore, from Proposition~\ref{prop1} we have:
\begin{multline*}
    \Gamma(t)\coloneq 1+5t+2t^2, \quad \text{and} 
    \\ \Gamma''(t)= (1+t)^5\times \left( 1+5\frac{t}{1+t}+2(\frac{t}{1+t})^2\right)=1+10t+32t^2+46t^3+31t^4+8t^5.
\end{multline*}

The Koszul property also gives us:
    $$H^\bullet(Q,t)=H^\bullet(G,t)=\frac{1+5t+2t^2}{1-t} \quad \text{and} \quad gocha(Q,t)=gocha(G,t)=\frac{1+t}{1-5t+2t^2}.$$




\bibliography{mybibtex}
\bibliographystyle{plain}

\end{document}